\documentclass[12pt]{article}

\usepackage{amsmath, amsthm, amssymb}
\usepackage{mathtools}
\usepackage{microtype}
\usepackage{enumitem}
\usepackage{needspace}
\usepackage{xcolor}
\usepackage{url}
\usepackage[margin=1in]{geometry}
\usepackage[
  pdfencoding=auto,
  colorlinks=true,
  linkcolor=mathrefblue,
  citecolor=mathrefblue,
  urlcolor=mathrefblue
]{hyperref}
\usepackage[
  backend=biber,
  style=numeric,
  sorting=nyt,
  giveninits=true,
  maxbibnames=99
]{biblatex}
\usepackage[nameinlink,noabbrev]{cleveref}

\definecolor{mathrefblue}{RGB}{27,73,129}
\setlist[enumerate, 1]{label=(\roman*), font=\upshape}
\setlist[itemize, 2]{label={$\circ$}}

\DeclareNameAlias{sortname}{given-family}
\DeclareNameAlias{default}{given-family}
\DeclareFieldFormat[article]{title}{#1}
\DeclareFieldFormat{pages}{#1}
\DeclareFieldFormat[misc]{title}{#1}
\DeclareFieldFormat[book]{title}{\mkbibemph{#1}}

\DeclareBibliographyDriver{article}{%
  \usebibmacro{bibindex}%
  \usebibmacro{begentry}%
  \printnames{author}%
  \setunit{\addperiod\space}\newblock
  \printfield{title}%
  \setunit{\addperiod\space}\newblock
  \printfield{journaltitle}%
  \setunit{\addcomma\space}%
  \printfield{volume}%
  \iffieldundef{number}
    {}
    {\printtext[parens]{\printfield{number}}}%
  \iffieldundef{pages}
    {\iffieldundef{eid}
      {}
      {\setunit{\addcolon}\printfield{eid}}}
    {\setunit{\addcolon}\printfield{pages}}%
  \setunit{\addcomma\space}\printdate
  \usebibmacro{finentry}%
}

\DeclareBibliographyDriver{book}{%
  \usebibmacro{bibindex}%
  \usebibmacro{begentry}%
  \printnames{author}%
  \setunit{\addperiod\space}\newblock
  \printfield{title}%
  \setunit{\addperiod\space}\newblock
  \printlist{publisher}%
  \setunit{\addcomma\space}\printdate
  \usebibmacro{finentry}%
}

\DeclareBibliographyDriver{misc}{%
  \usebibmacro{bibindex}%
  \usebibmacro{begentry}%
  \printnames{author}%
  \setunit{\addperiod\space}\newblock
  \printfield{title}%
  \setunit{\addperiod\space}\newblock
  \printfield{howpublished}%
  \setunit{\addperiod\space}\newblock
  \iffieldundef{eprint}
    {}
    {\printtext{arXiv:}%
     \printtext{\href{https://arxiv.org/abs/\thefield{eprint}}
     {\thefield{eprint}}}}%
  \setunit{\addcomma\space}\printdate
  \usebibmacro{finentry}%
}

\theoremstyle{plain}
\newtheorem{theorem}{Theorem}[section]
\newtheorem{corollary}[theorem]{Corollary}
\newtheorem{lemma}[theorem]{Lemma}

\theoremstyle{definition}
\newtheorem{definition}[theorem]{Definition}

\numberwithin{equation}{section}

\crefname{theorem}{Theorem}{Theorems}
\Crefname{theorem}{Theorem}{Theorems}

\crefname{lemma}{Lemma}{Lemmas}
\Crefname{lemma}{Lemma}{Lemmas}

\crefname{corollary}{Corollary}{Corollaries}
\Crefname{corollary}{Corollary}{Corollaries}

\crefname{proposition}{Proposition}{Propositions}
\Crefname{proposition}{Proposition}{Propositions}

\crefname{definition}{Definition}{Definitions}
\Crefname{definition}{Definition}{Definitions}

\crefname{remark}{Remark}{Remarks}
\Crefname{remark}{Remark}{Remarks}

\crefname{section}{Section}{Sections}
\Crefname{section}{Section}{Sections}

\crefname{subsection}{Section}{Sections}
\Crefname{subsection}{Section}{Sections}

\crefname{equation}{Eq.}{Eqs.}
\Crefname{equation}{Eq.}{Eqs.}
\creflabelformat{equation}{#2(#1)#3}

\DeclareMathOperator{\wt}{wt}
\DeclareMathOperator{\supp}{supp}
\DeclareMathOperator{\diam}{diam}

\allowdisplaybreaks
\title{Bounds and extremal structure of codes
with consecutive even distances in Hamming spaces}
\author{Yan Zhu\thanks{School of Mathematics, University of Shanghai for Science and Technology, Shanghai, 200093, China.  \texttt{zhuyan@usst.edu.cn}},  Wenguo Tian}
\begin{document}
\date{  }
\maketitle

\begin{abstract}
Let $A_q(n,D)$ denote the maximum size of a code in the $q$-ary Hamming
space $H(n,q)$ in which the distance between any two distinct codewords belongs to $D$. In this paper, we investigate $A_q(n,D_{s,t})$
with $D_{s,t}=\{2s,2s+2,\ldots,2t\}$ for $1\le s\le t$
and study the extremal structure of such codes. 
For fixed $q,s,t$ and sufficiently large $n$, we show that deleting $O_{q,s,t}(n^{t-s})$ codewords from any $D_{s,t}$-distance code leaves a code that is Hamming-isometric to a binary constant-weight code whose supports are $t$-sets with pairwise intersections of size at most $t-s$. 
Combining the resulting packing bound with a matching construction from combinatorial designs, we obtain $A_q(n,D_{s,t}) = \frac{(s-1)!}{t!} n^{t-s+1} + O_{q,s,t}(n^{t-s})$ as $n \to \infty$. For $q,t\ge 2$ and $n\ge 2t+t^2 4^{t+1}q^2$, we prove that $A_q(n,D_{1,t}) = A_2(n,D_{1,t})= \sum_{j=0}^{t} \binom{n-1}{j}$, and every extremal $D_{1,t}$-distance code is Hamming-isometric to the binary code consisting of all words with weights in $\{t, t-2, \ldots\}$.
\end{abstract}


\section{Introduction}
Determining the largest codes under restrictions on their pairwise distances is a classical problem in coding theory.
Throughout this paper, $q\ge2$ is an integer. Let $\Sigma_q = \{0,1,\dots,q-1\}$ be an alphabet of size $q$, and let $H(n,q) = \Sigma_q^n$ denote the corresponding Hamming space. Given a set $D$ of positive integers, a code $C \subseteq H(n,q)$ is called a $D$-distance code if $d_H(x,y) \in D$ for all distinct $x,y \in C$, where $d_H$ denotes the Hamming distance. Let $A_q(n,D)$ denote the maximum size of such a code. For integers $1\le s\le t$, we consider sets of
consecutive even distances of the form $D_{s,t} = \{2s,2s+2,\dots,2t\}, $
and write $D_t = D_{1,t}$. For background on Hamming spaces and coding theory, we refer to~\cite{hamming1950,macwilliams}.

In the binary case $H(n,2)$, the Hamming distance between two codewords equals the size of the symmetric difference of their supports. This naturally connects restricted distance problems to restricted intersection problems in extremal set theory, including the classical results of Erd\H{o}s--Ko--Rado, Katona, and Wilson~\cite{ekr,katona,wilson-ekr}. 
Closely related are the diameter problems in Hamming spaces. Kleitman~\cite{kleitman} determined the maximum size of a subset of the binary Hamming space with a prescribed diameter, while Frankl~\cite{frankl2017diameter} investigated the stability of extremal families. The diameter problem in $q$-ary Hamming
spaces was solved by Ahlswede and Khachatrian~\cite{ahlswede}.  
Codes with prescribed distance sets have been studied using both algebraic and combinatorial methods~\cite{delsarte,rcw,franklwilson,
franklrodl,alonbabaisuzuki,keevashlong2017}.
For further results on binary codes with few distances, see Barg et al.~\cite{barg}. 
Dong et al.~\cite{dong} determined the leading term
of $A_2(n,D)$ as $n\to\infty$ when $D$ is a homogeneous
arithmetic progression, including $D_{s,t}$ as a special case.
They also determined the exact value of $A_2(n,D_t)$.

In the nonbinary case, the Hamming distance also depends
on the symbols in the common support of two words.
Boyvalenkov et al.~\cite{boyvalenkov} investigated codes
with two prescribed distances and obtained upper bounds
through linear programming and spherical two-distance sets.
They also conjectured that $A_q(n,D_2)=1+\binom{n}{2}$
for $q\in\{2,3,4\}$ and $n\ge6$.
Lin, Djaljapayan and Yu~\cite{lin2026} proved the conjecture for $q\in\{3,4\}$ and $n\ge 6$. 
For $q\ge5$, they~\cite{sharp2026}
proved the same equality for all $n\ge N(q)$, where $N(q)$ is explicitly determined.

A natural problem is to determine whether larger $q$ changes the leading term of
$A_q(n,D_{s,t})$ for fixed $q,s,t$ as $n\to\infty$.
For $D_t$ with $t\ge3$, a further problem is to determine whether
$A_q(n,D_t)=A_2(n,D_t)$ for sufficiently large $n$ and to
characterize the extremal codes.

The paper is organized as follows.
In \cref{sec:binary-exact}, we give an alternative proof of the known exact formula for $A_2(n,D_t)$ using Kleitman's diameter theorem.
For $n \ge 2t+3$, we determine the extremal structure of such a code up to a Hamming isometry.
In \cref{sec:binary-asymptotic}, for fixed integers $2\le s\le t$
and sufficiently large $n$, we prove that, after a suitable
translation, the supports of all but $O_{s,t}(n^{t-s})$ codewords
in any binary $D_{s,t}$-distance code are $2t$-sets containing a
common $t$-set.
In \cref{sec:q-ary}, for fixed integers $q,s,t$
with $1\le s\le t$ and sufficiently large $n$, we show that deleting
$O_{q,s,t}(n^{t-s})$ codewords from any $q$-ary
$D_{s,t}$-distance code leaves a code that is Hamming-isometric
to a binary code of constant weight $t$, which yields
\[
    A_q(n,D_{s,t})
    = \frac{(s-1)!}{t!}n^{t-s+1}
      + O_{q,s,t}(n^{t-s}),
    \quad n\to\infty.
\]
In \cref{sec:exact}, we prove that, for integers $t\ge2$ and
$n\ge2t+t^2 4^{t+1}q^2$,
\[
    A_q(n,D_t)=A_2(n,D_t)
    =\sum_{j=0}^{t}\binom{n-1}{j}.
\]
Moreover, we classify the extremal structure of such a code.

\section{Exact bounds and extremal structure of binary \texorpdfstring{$D_t$}{Dt}-distance codes}\label{sec:binary-exact}

In this section, we establish the bound for binary $D_t$-distance codes via Kleitman's diameter theorem~\cite{kleitman} and characterize the structure of extremal codes using Frankl's uniqueness theorem~\cite{frankl2017diameter}. 

We identify the binary Hamming space $H(n,2)$ with the vector
space $\mathbb F_2^n$. For a word $x$, let $\wt(x)$
denote its Hamming weight, i.e., the number of its
nonzero coordinates. For integers $m,d\ge0$, let
\[
    M(m,d) = \max\left\{|B| : \emptyset \neq B
    \subseteq \mathbb{F}_2^m,\ \diam(B) \le d\right\},
\]
where $\diam(B) = \max_{u,v \in B} d_H(u,v)$.
Observe that $M(0,d) = 1$ and $M(m,d) = 2^m$ for $d \ge m$.
\begin{lemma}[\cite{kleitman,huang}]\label{lem:kleitman}
  For integers $n \ge 1$ and $0 \le d < n$,
  \[
    M(n,d) =
    \begin{cases}
      \displaystyle\sum_{j=0}^{d/2}\binom{n}{j},         & d \text{ is even}, \\[2mm]
      \displaystyle 2\sum_{j=0}^{(d-1)/2}\binom{n-1}{j}, & d \text{ is odd}.
    \end{cases}
  \]
For even $d$, this maximum is attained by a Hamming ball of radius $d/2$. For odd $d$, it is attained by the Cartesian product of $\{0,1\}$ and an $(n-1)$-dimensional Hamming ball of radius $(d-1)/2$.
\end{lemma}

\begin{lemma}[\cite{frankl2017diameter}]\label{lem:frankl}
Let $t \ge 1$ and $n \ge 2t+2$. If a subset $B \subseteq H(n,2)$ has diameter at most $2t$ and
$|B| = \sum_{j=0}^{t}\binom{n}{j},$
then $B$ must be a Hamming ball of radius $t$.
\end{lemma}
For $\varepsilon\in\{0,1\}$, let
$V_\varepsilon=\{x\in\mathbb F_2^n:\wt(x)\equiv\varepsilon\pmod 2\}$.
Since $d_H(x,y)\equiv\wt(x)+\wt(y)\pmod 2$, every code with even
pairwise distances is contained in either $V_0$ or $V_1$.
Flipping the last coordinate interchanges $V_0$ and $V_1$.

We use the parity projection from Frankl's proof~\cite[Section~4]{frankl2017diameter}.
For $u\in\mathbb F_2^{n-1}$, define
\[
  p(u)=\sum_{i=1}^{n-1}u_i\pmod 2,
  \quad \varphi(u)=(u,p(u)).
\]
The projection onto the first $n-1$ coordinates is the inverse of $\varphi\colon\mathbb F_2^{n-1}\to V_0$. For
$u,v\in\mathbb F_2^{n-1}$, put $h=d_H(u,v)$. 
The parity bits $p(u)$ and $p(v)$ differ exactly
when $h$ is odd. Hence
\begin{equation}\label{eq:2-1}
  d_H(\varphi(u),\varphi(v))
  =h+(h\bmod 2)
  =2\left\lceil\frac h2\right\rceil .
\end{equation}
Let $e_n$ be the last unit vector and put
$\varphi_\varepsilon(u)=\varphi(u)+\varepsilon e_n$. Define
\[
  \mathcal E_t(n)
  =\{x\in\{0,1\}^n:\wt(x)\le t,\ \wt(x)\equiv t\pmod 2\}.
\]
Dong et al.~\cite[Theorem~1.4]{dong} determined $A_2(n,D_t)$. We give an alternative proof via parity projection and classify the extremal codes for $n\ge 2t+3$.

\begin{theorem}\label{thm:parity}
For all integers $n,t\ge 1$,
\[
  A_2(n,D_t)=
  \begin{cases}
    2^{n-1}, & n\le 2t+1,\\[2mm]
    \displaystyle\sum_{j=0}^t\binom{n-1}{j}, & n\ge 2t+2.
  \end{cases}
\]
If $n\ge 2t+3$, every extremal $D_t$-distance code is
Hamming-isometric to $\mathcal E_t(n)$.
\end{theorem}

\begin{proof}
Up to flipping the last coordinate, every $D_t$-distance code is
contained in $V_0$. For distinct $u,v\in\mathbb F_2^{n-1}$,
\cref{eq:2-1} gives
\[
  d_H(\varphi(u),\varphi(v))\in D_t
  \quad\Longleftrightarrow\quad
  1\le d_H(u,v)\le 2t.
\]
Thus $A_2(n,D_t)=M(n-1,2t)$. If $n\le 2t+1$, the entire
$(n-1)$-cube has diameter at most $2t$. If $n\ge 2t+2$,
\cref{lem:kleitman} gives the stated sum.

Write $B_t(a)$ for the ball of radius $t$ centered at
$a\in\mathbb F_2^{n-1}$ and put $\varepsilon=t\bmod 2$.
The last coordinate of $\varphi_\varepsilon(u)$ is $1$ exactly when
$\wt(u)\not\equiv t\pmod 2$. 
In that case, $\wt(u)\le t$ implies
$\wt(u)\le t-1$. 
Hence $\wt(\varphi_\varepsilon(u))\le t$ if and
only if $\wt(u)\le t$. Since $\varphi_\varepsilon$ is a bijection
onto $V_\varepsilon$, we obtain
\[
  \mathcal E_t(n)=\varphi_\varepsilon(B_t(0)),
  \quad |\mathcal E_t(n)|=\sum_{j=0}^t\binom{n-1}{j}
  \quad(n\ge 2t+2).
\]
Now let $n\ge 2t+3$ and let $C\subseteq V_0$ be extremal.
The projected code $\varphi^{-1}(C)$ has diameter at most $2t$ and size $M(n-1,2t)$. Since $n-1\ge 2t+2$,
\cref{lem:frankl} gives $\varphi^{-1}(C)=B_t(a)$ for some
$a\in\mathbb F_2^{n-1}$.
By linearity of $\varphi$,
\[
  C=\varphi(B_t(0))+\varphi(a)
   =\mathcal E_t(n)+\varepsilon e_n+\varphi(a).
\]
Therefore, translating $C$ gives $\mathcal E_t(n)$, which yields the conclusion.
\end{proof}
\section{Asymptotic bound and structure of binary \texorpdfstring{$D_{s,t}$}{D(s,t)}-distance codes}\label{sec:binary-asymptotic}

For fixed integers $2\le s\le t$, we prove that,
after a suitable translation, the supports of all but
$O_{s,t}(n^{t-s})$ codewords in any binary
$D_{s,t}$-distance code are $2t$-sets containing
a common $t$-set.
A construction based on designs gives a matching
asymptotic lower bound.

For a word $x=(x_i)_{i\in I}$ on a finite coordinate set $I$,
let $\supp(x)=\{i\in I:x_i\ne0\}$,
and write $[n]=\{1,\dots,n\}$.
For a binary code $C\subseteq\mathbb F_2^n$,
consider the associated set family
$\mathcal F=\{\supp(x):x\in C\}\subseteq 2^{[n]}$.
Then $C$ is a $D_{s,t}$-distance code if and only if
\[
    |A \triangle B| \in D_{s,t}
    \quad (A,B \in \mathcal{F},\ A \neq B),
\]
where $A \triangle B = (A \setminus B) \cup (B \setminus A)$
denotes the symmetric difference of $A$ and $B$. For $E \subseteq [n]$, write
$\mathcal{F} \triangle E = \{A \triangle E : A \in \mathcal{F}\}$.
This operation preserves pairwise symmetric difference sizes.
In particular, if $E \in \mathcal{F}$, then
$\varnothing \in \mathcal{F} \triangle E$.

For a finite set $I \subset [n]$, let $\binom{I}{k}$ denote
the family of all $k$-element subsets of $I$.
For $X,Y\in\binom{I}{k}$, the Johnson distance is given by
$d_J(X,Y)=k-|X\cap Y|=\frac12|X\triangle Y|$.
It follows that
\begin{equation}\label{eq:3.1}
    d_J(X,Y) \ge s \iff |X \cap Y| \le k-s.
\end{equation}

\subsection{Upper bounds under distance and intersection constraints}
In this subsection, we collect three bounds needed for
the structural reduction and the asymptotic upper bound.
The first is Delsarte's polynomial bound for codes with
few distinct Hamming distances~\cite{delsarte}.
\begin{lemma}\label{lem:delsarte}
Let $C\subseteq H(n,q)$ be a $D$-distance code with
$|D|=u$. Then
\begin{equation}\label{eq:3.2}
   |C|\le\sum_{j=0}^{\min\{u,n\}}\binom{n}{j}(q-1)^j.
\end{equation}
\end{lemma}

\begin{proof}
For $x\in C$, put $P_x(y)=\prod_{d\in D}(d_H(x,y)-d)$.
Write $\delta_{v,w}$ for the Kronecker delta, which equals $1$ if $v=w$ and $0$ otherwise. For $x,y\in C$, we have
\[
  P_x(y)=\left(\prod_{d\in D}(-d)\right)\delta_{x,y}.
\]
Thus the evaluation matrix $(P_x(y))_{x,y\in C}$ is diagonal with nonzero diagonal entries, so the functions $\{P_x\mid x\in C\}$ are linearly independent.
For $i\in[n]$ and $a\in\Sigma_q\setminus\{0\}$, put
$z_{i,a}(y)=\delta_{y_i,a}$. Then
\[
  d_H(x,y)
  =\sum_{i:x_i=0}\sum_{a=1}^{q-1}z_{i,a}(y)
   +\sum_{i:x_i\ne0}\bigl(1-z_{i,x_i}(y)\bigr).
\]
Each $P_x$ has degree at most $u$ in the functions $z_{i,a}$. Using $z_{i,a}z_{i,b}=\delta_{a,b}z_{i,a}$, we can write each $P_x$ as a linear combination of products $\prod_{i\in I}z_{i,a_i}$ with $I\subseteq[n]$, $|I|\le u$, and $a_i\in\Sigma_q\setminus\{0\}$. There are $\sum_{j=0}^{\min\{u,n\}}\binom{n}{j}(q-1)^j$ such
products. 
The linear independence of the $P_x$ therefore gives
inequality~\eqref{eq:3.2}.
\end{proof}
For later use, we give the definition of combinatorial designs.
\begin{definition}[{\cite[Definition~(1.1)]{cameron-vanlint}}]
For integers $1\le r\le t< n$ and $\lambda\ge1$, an
$r$-$(n,t,\lambda)$ design is a family
$\mathcal D\subseteq\binom{[n]}{t}$ such that every $r$-subset
of $[n]$ is contained in exactly $\lambda$ blocks in
$\mathcal D$. 
\end{definition}

\begin{lemma}[{\cite[Theorem~3]{rcw}}]\label{lem:rcw}
Let $\mathcal{F} \subseteq \binom{[n]}{k}$. Suppose there exists a set $L \subseteq \{0, 1, \ldots, k-1\}$ such that $|A \cap B| \in L$ for all distinct $A, B \in \mathcal{F}$. Then $|\mathcal{F}| \le \binom{n}{|L|}$.
\end{lemma}
When $L=\varnothing$, \cref{lem:rcw} implies $|\mathcal F|\le 1$.

\begin{lemma}\label{lem:packing}
Let $1\le s\le k\le n$ and
$\mathcal F\subseteq\binom{[n]}{k}$.
If $d_J(R,R')\ge s$ for all distinct
$R,R'\in\mathcal F$, then
  \[
    |\mathcal{F}| \le \frac{\binom{n}{k-s+1}}{\binom{k}{k-s+1}}.
  \]
\end{lemma}

\begin{proof}
By \cref{eq:3.1}, any two distinct members of $\mathcal{F}$ intersect in at most $k-s$ elements. Thus each $(k-s+1)$-element subset of $[n]$ is contained in at most one member of $\mathcal{F}$. Counting these subsets gives
  \[
    |\mathcal{F}| \binom{k}{k-s+1} \le \binom{n}{k-s+1}.
  \]
\end{proof}

\subsection{Reduction of binary codewords to sets containing a fixed \texorpdfstring{$t$}{t}-set}
In this subsection, we show that, after a suitable translation, the supports of all but $O_{s,t}(n^{t-s})$ codewords in a binary $D_{s,t}$-distance code are $2t$-sets containing a common $t$-set.
\begin{theorem}\label{thm:main-structure}
Fix integers $2\le s\le t$ and set $r=t-s+1$.
There exist constants $K=K(s,t)>0$ and $n_0=n_0(s,t)$ with the
following property. If $n\ge n_0$ and
$\varnothing\ne\mathcal{F}\subseteq 2^{[n]}$ satisfies
$|A\triangle B|\in D_{s,t}$ for all distinct $A,B\in\mathcal{F}$,
then there exist $E\in\mathcal{F}$ and $S\in\binom{[n]}{t}$ such that
\begin{equation}\label{eq:3.3}
  \left|(\mathcal{F}\triangle E)\setminus
  \left\{A\in\binom{[n]}{2t}:S\subseteq A\right\}\right|
  \le K n^{r-1}.
\end{equation}
\end{theorem}

\begin{proof} 
Assume $n\ge 4t$. If $|A\triangle B|\in D_{s,t}\setminus\{2t\}$ for all distinct $A,B\in\mathcal{F}$, then \cref{lem:delsarte}
with $q=2$ gives 
\[
  |\mathcal{F}|
  \le \sum_{j=0}^{r-1}\binom{n}{j}
  = O_{s,t}(n^{r-1}).
\]
In this case, any $E\in\mathcal{F}$ and $S\in\binom{[n]}{t}$ suffice.
Otherwise, choose $E,E'\in\mathcal{F}$ with $|E\triangle E'|=2t$
and put $\mathcal{G}=\mathcal{F}\triangle E$ and $T=E\triangle E'$.

\addvspace{\medskipamount}
\noindent\textbf{Step 1. Reduction to the layer $|A\setminus T|=t$.}
\par\addvspace{\smallskipamount}
\noindent 
We retain precisely those members $A\in\mathcal G$ with $|A\cap T|=|A\setminus T|=t$, and show that the number of deleted members is $O_{s,t}(n^{r-1})$.

For $A\in\mathcal{G}$, write $U=A\cap T$,  $B=A\setminus T$ and set $b=|B|$.
Since $\varnothing,T\in\mathcal{G}$ and $|T|=2t$, 
\[
  |U|+|B|=|A|\le 2t,\quad
  2t-|U|+|B|=|A\triangle T|\le 2t.
\]
Thus $b\le |U|\le 2t-b$. In particular, $b\le t$, with $|U|=t$
whenever $b=t$. The retained family is therefore
\[
  \mathcal M=\{A\in\mathcal G:|A\setminus T|=t\},
\]
and the deleted members are exactly those with $b<t$.
To count them, fix $U\subseteq T$ and $0\le b<t$, and define
\[
  \mathcal B_{U,b}
  =\left\{B\in\binom{[n]\setminus T}{b}: U\cup B\in\mathcal G\right\}.
\]
For distinct $B,B'\in\mathcal B_{U,b}$, we have
\[
  2s\le |(U\cup B)\triangle(U\cup B')|
      = |B\triangle B'| = 2\bigl(b-|B\cap B'|\bigr).
\]
If $b<s$, then $|\mathcal B_{U,b}|\le 1$.
If $b\ge s$, \cref{lem:packing} gives
\[
  |\mathcal B_{U,b}|
  \le \frac{\binom{n-2t}{b-s+1}}{\binom{b}{b-s+1}}
  = O_{s,t}(n^{b-s+1}).
\]
Since $b-s+1\le t-s=r-1$, we have
$|\mathcal B_{U,b}|=O_{s,t}(n^{r-1})$. 
 Summing over the $2^{2t}t$
possible pairs $(U,b)$ gives
\begin{equation}\label{eq:3.7}
  |\mathcal G\setminus\mathcal M|
  =\sum_{U\subseteq T}\sum_{b=0}^{t-1}|\mathcal B_{U,b}|
  =O_{s,t}(n^{r-1}).
\end{equation}

\Needspace{5\baselineskip}
\addvspace{\medskipamount}
\noindent\textbf{Step 2. Finding a common $t$-subset $S$.}
\par\addvspace{\smallskipamount}
\noindent 
We show that there is a set $S\in\binom{T}{t}$ such that $A\cap T=S$
for all but $O_{s,t}(n^{r-1})$ members $A\in\mathcal M$.

If $\mathcal M=\varnothing$, the theorem follows
from \cref{eq:3.7} by choosing any $S\in\binom{T}{t}$.
Otherwise, for each $U\in\binom{T}{t}$, define
\[
  \mathcal{R}_U
  =\left\{R\in\binom{[n]\setminus T}{t}:U\cup R\in\mathcal{M}\right\}.
\]
For distinct $R,R'\in\mathcal{R}_U$, the distance condition gives
\begin{equation}\label{eq:3.5}
  |R\cap R'|\le t-s=r-1.
\end{equation}
Choose $S\in\binom{T}{t}$ with $\mathcal R_S\ne\varnothing$
and fix $R_0\in\mathcal R_S$.
Fix $U\in\binom{T}{t}$ with $U\ne S$. For every $R\in\mathcal{R}_U$,
\[
  |(U\cup R)\triangle(S\cup R_0)|
  =|U\triangle S|+2t-2|R\cap R_0|\le 2t.
\]
Since $U\ne S$, it follows that $R\cap R_0\ne\varnothing$.
For $i\in R_0$, put
$\mathcal{R}_{U,i}=\{R\in\mathcal{R}_U:i\in R\}$.
By inequality~\eqref{eq:3.5}, the intersection sizes of distinct members of
$\mathcal R_{U,i}$ lie in
$L_r=\{\ell\in\mathbb Z:1\le \ell\le r-1\}$.
Since $|L_r|=r-1$, \cref{lem:rcw} gives $|\mathcal R_{U,i}|\le \binom{n-2t}{r-1}.$
As every member of $\mathcal{R}_U$ meets $R_0$, we have
\[
  |\mathcal{R}_U|
  \le \sum_{i\in R_0}|\mathcal{R}_{U,i}|
  \le t\binom{n-2t}{r-1}
  =O_{s,t}(n^{r-1}).
\]
The number of members of $\mathcal{G}$ outside
$\{S\cup R:R\in\mathcal{R}_S\}$ is at most
\[
  |\mathcal{G}\setminus\mathcal{M}|
  +\sum_{\substack{U\in\binom{T}{t}\\ U\ne S}}|\mathcal{R}_U|
  =O_{s,t}(n^{r-1}).
\]
Each $S\cup R$ with $R\in\mathcal{R}_S$ is a $2t$-set containing
$S$. Since $\mathcal{G}=\mathcal{F}\triangle E$, this proves
inequality~\eqref{eq:3.3}.
\end{proof}

\subsection{Asymptotic bounds for \texorpdfstring{$A_2(n, D_{s,t})$}{A2(n, D(s,t))}}
To obtain the asymptotic lower bound, we use the following existence theorem
for designs due to Keevash~\cite{keevash}.

\begin{lemma}[\cite{keevash}]\label{lem:keevash}
Let $2\le r<t$ be fixed integers. For all sufficiently large $n$
satisfying the divisibility conditions
\[
  \binom{t-i}{r-i}\Bigm|\binom{n-i}{r-i}
  \quad (0\le i<r),
\]
there exists an $r$-$(n,t,1)$ design.
\end{lemma}

\begin{lemma}\label{lem:packing-construction}
Let $1\le r<t$ be fixed integers. For all sufficiently large $n$,
there exists a family $\mathcal{F}\subseteq\binom{[n]}{t}$ such that
$|R\cap R'|\le r-1$ for all distinct $R,R'\in\mathcal{F}$ and
\[
  |\mathcal{F}|
  \ge \frac{\binom{n}{r}}{\binom{t}{r}}-O_{r,t}(n^{r-1}).
\]
\end{lemma}

\begin{proof}
For $r=1$, take $\lfloor n/t\rfloor$ pairwise disjoint $t$-sets.

Suppose $2\le r<t$. Put $L=(t!)^2$ and choose $n'$ with
$n\le n'<n+L$ and $n'\equiv t\pmod L$. Write $n'=t+hL$.
For $0\le i<r$, Vandermonde's identity gives
\[
  \binom{n'-i}{r-i}
  =\binom{t-i}{r-i}
   +\sum_{j=1}^{r-i}\binom{hL}{j}\binom{t-i}{r-i-j}.
\]
For $1\le j\le r-i$, each summand in the above expansion with $j\ge 1$ is divisible by $\binom{t-i}{r-i}$.
It follows that $\binom{t-i}{r-i}\mid\binom{n'-i}{r-i}$.
By \cref{lem:keevash}, for sufficiently large $n'$
there exists an $r$-$(n',t,1)$ design
$\mathcal D\subseteq\binom{[n']}{t}$.
By double counting,
\[
  |\mathcal{D}|=\frac{\binom{n'}{r}}{\binom{t}{r}},
  \quad
  |\{B\in\mathcal{D}:x\in B\}|
  =\frac{\binom{n'-1}{r-1}}{\binom{t-1}{r-1}}, \quad \forall x\in [n'].
\]
Set $\mathcal{F}=\{B\in\mathcal{D}:B\subseteq[n]\}$.
For distinct $R,R'\in\mathcal F$, we have
$|R\cap R'|\le r-1$. Since
\[
  \mathcal D\setminus\mathcal F
  =\bigcup_{x\in[n']\setminus[n]}
  \{B\in\mathcal D:x\in B\},
\]
we have
\[
  \begin{aligned}
  |\mathcal{F}|
  &\ge \frac{\binom{n'}{r}}{\binom{t}{r}}
     -(n'-n)\frac{\binom{n'-1}{r-1}}{\binom{t-1}{r-1}}
  \ge \frac{\binom{n}{r}}{\binom{t}{r}}-O_{r,t}(n^{r-1}),
  \end{aligned}
\]
where the last inequality uses $n\le n'<n+L$.
\end{proof}
Finally, we give the main result of this section.
\Needspace{11\baselineskip}
\begin{theorem}\label{thm:asymptotic}
Let $2 \le s \le t$ be fixed integers and set $r = t - s + 1$. Then there exist constants $K = K(s,t) > 0$ and $n_0 = n_0(s,t)$ such that for every $n \ge n_0$,  we have \begin{equation}\label{eq:3.6}
    A_2(n, D_{s,t}) \le \frac{\binom{n-t}{r}}{\binom{t}{r}} + K n^{r-1}.
  \end{equation}
Moreover, $A_2(n, D_{s,t}) = \frac{(s-1)!}{t!} n^r + O_{s,t}(n^{r-1})$ 
as $n \to \infty$.
\end{theorem}

\begin{proof}
Let $\mathcal F\subseteq 2^{[n]}$ satisfy
$|A\triangle B|\in D_{s,t}$ for all distinct
$A,B\in\mathcal F$ and $|\mathcal F|=A_2(n,D_{s,t})$.
Let $K$ be the constant in \cref{thm:main-structure}.
Choose $n_0$ sufficiently large for both
\cref{thm:main-structure,lem:packing-construction}.
For $n\ge n_0$, choose $E$ and $S$ as in
\cref{thm:main-structure}, and put
\[
  \mathcal R=
  \{A\setminus S:A\in\mathcal F\triangle E,\
  |A|=2t,\ S\subseteq A\}.
\]
For distinct $R,R'\in\mathcal R$, we have
$d_J(R,R')\ge s$.
By \cref{thm:main-structure,lem:packing}, we obtain
   \[
    A_2(n,D_{s,t})=|\mathcal{F}| \le |\mathcal{R}| + K n^{r-1} \le \frac{\binom{n-t}{r}}{\binom{t}{r}} + K n^{r-1}.
  \]
To obtain the asymptotic formula for $A_2(n,D_{s,t})$, apply \cref{lem:packing-construction}
on $[n]\setminus S$ to obtain a family $\mathcal R^*$
of $t$-sets with $|R\cap R'|\le t-s$ for distinct
$R,R'\in\mathcal R^*$.
Thus $|R\triangle R'|\in D_{s,t}$ for distinct
$R,R'\in\mathcal R^*$.
Therefore,
\[
  A_2(n,D_{s,t})\ge |\mathcal{R}^{\ast}|
  \ge \frac{\binom{n-t}{r}}{\binom{t}{r}}-O_{s,t}(n^{r-1}).
\]
Since $\frac{\binom{n-t}{r}}{\binom{t}{r}} = \frac{(s-1)!}{t!} n^r + O_{s,t}(n^{r-1})$, 
the result follows.
\end{proof}

\section{Asymptotic bounds of \texorpdfstring{$q$}{q}-ary \texorpdfstring{$D_{s,t}$}{D(s,t)}-distance codes}\label{sec:q-ary}
We extend the structural reduction in
\cref{sec:binary-asymptotic} to $q$-ary codes and derive
the asymptotic value of $A_q(n,D_{s,t})$.

For a finite coordinate set $I\subseteq\mathbb Z_{>0}$,
we regard $\Sigma_q^{|I|}$ as the space of words
$(x_i)_{i\in I}$ indexed by $I$, with the coordinates
listed in increasing order.

For $P\subseteq[n]$ and $x\in H(n,q)$, put
$x|_P=(x_i)_{i\in P}\in\Sigma_q^{|P|}$.
We write $x=(p,u)$ with $p=x|_P$ and
$u=x|_{[n]\setminus P}$, retaining the original coordinate
indices. For $x,y\in H(n,q)$,
\[
  x|_P=y|_P
  \quad\Longrightarrow\quad
  d_H(x,y)=d_H(x|_{[n]\setminus P},y|_{[n]\setminus P}).
\]
For $R\subseteq I$, define the indicator vector
$\mathbf{1}_R^I\in\{0,1\}^{|I|}$ by
\[
  (\mathbf{1}_R^I)_i=
  \begin{cases}
    1,& i\in R,\\
    0,& i\in I\setminus R.
  \end{cases}
\]
We write $\mathbf{1}_R$ when $I$ is clear from the context.
\begin{definition}
For fixed $I\subset [n]$, 
 a coordinatewise Hamming isometry on $I$ is a map of the following form
  \[x\mapsto(\psi_i(x_i))_{i\in I}, \quad x\in\Sigma_q^{|I|},\]
where each $\psi_i$ is a permutation of $\Sigma_q$. 
\end{definition}

We use $\Psi$ to denote such a map with $\psi_i(0)=0$
for every $i\in I$. The map $\Psi$ preserves Hamming distances and weights.
Throughout this section, fix integers $q,s,t$ with $1\le s\le t$, and put $r=t-s+1$.

\subsection{Reduction of \texorpdfstring{$q$}{q}-ary to binary codes}

We first establish a packing bound for constant-weight codes.

\begin{lemma}\label{lem:q-fixed-weight}
Let $n\ge k\ge s-1\ge0$ and put $h=k-s+1$.
Suppose $B\subseteq H(n,q)$ has constant weight $k$ and
$d_H(x,y)\ge2s$ for distinct $x,y\in B$. Then
  \[
    |B| \le \frac{(q-1)^h \binom{n}{h}}{\binom{k}{h}}.
  \]
\end{lemma}

\begin{proof}
For each $x\in B$, consider the $\binom{k}{h}$ pairs
$(J,x|_J)$ with $J\in\binom{\supp(x)}{h}$.
Suppose $(J,x|_J)=(J',y|_{J'})$ for  $x\neq y\in B$.
Then $J=J'\subseteq\supp(x)\cap\supp(y)$ and $x|_J=y|_J$. Hence
\[
  d_H(x,y)
  \le \bigl|(\supp(x)\cup\supp(y))\setminus J\bigr|
  \le 2(k-h)=2s-2,
\]
which gives a contradiction. Thus each pair is counted at most once.
Counting these pairs gives
\[
  |B|\binom{k}{h}\le\binom{n}{h}(q-1)^h.
\]
\end{proof}
We use the packing bound in \cref{lem:q-fixed-weight}
to reduce $q$-ary constant-weight codes to binary codes.

\begin{lemma}\label{lem:symbol-unify}
For $n\ge t$, let $B\subseteq H(n,q)$ be a
$D_{s,t}$-distance code of constant weight $t$.
Then there exist a subcode $B_0\subseteq B$ and a
coordinatewise Hamming isometry $\Psi$ fixing
$\mathbf{0}$ such that
\[
  |B\setminus B_0|=O_{q,s,t}(n^{r-1})
  \quad\text{and}\quad
  \Psi(B_0)\subseteq
  \left\{\mathbf{1}_R:R\in\binom{[n]}{t}\right\}.
\]
\end{lemma}

\begin{proof}
Put $I=\bigcup_{x\in B}\supp(x)$. For $i\in I$,
choose $a_i\in\{x_i:x\in B\}\setminus\{0\}$
and a permutation $\psi_i$ of $\Sigma_q$ satisfying
$\psi_i(0)=0$ and $\psi_i(a_i)=1$.
For $i\in[n]\setminus I$, let $\psi_i=\mathrm{id}$.
Put $\Psi(x)=(\psi_i(x_i))_{i\in[n]}$.
If $s=t$, then for distinct $x,y\in B$,
\[
  d_H(x,y)=2t
  \quad\Longrightarrow\quad
  \supp(x)\cap\supp(y)=\varnothing.
\]
Hence $\Psi(x)=\mathbf{1}_{\supp(x)}$ for every $x\in B$,
and we may take $B_0=B$.

Suppose $s<t$, so $r\ge2$. Fix $i\in I$ and choose
$y\in B$ with $y_i=a_i$.
For $x\in B$ with $x_i\notin\{0,a_i\}$, we have $\supp(x)\cap(\supp(y)\setminus\{i\})\ne\varnothing,$
since otherwise $d_H(x,y)=2t-1\notin D_{s,t}$.
Fix $b\in\Sigma_q\setminus\{0,a_i\}$,
$j\in\supp(y)\setminus\{i\}$, and $c\in\Sigma_q\setminus\{0\}$.
Put $Q=[n]\setminus\{i,j\}$ and
\[
  B'=\{x|_Q:x\in B,\ x_i=b,\ x_j=c\}.
\]
Then $B'$ has constant weight $t-2$,
$d_H(u,v)\ge2s$ for distinct $u,v\in B'$, and $|B'|=|\{x\in B:x_i=b,\ x_j=c\}|.$
By \cref{lem:q-fixed-weight},
\[
  |\{x\in B:x_i=b,\ x_j=c\}|
  \le\frac{(q-1)^{r-2}\binom{n-2}{r-2}}{\binom{t-2}{r-2}}.
\]
Consequently,
\[
  |\{x\in B:x_i\notin\{0,a_i\}\}|
  \le(q-2)(t-1)(q-1)
  \frac{(q-1)^{r-2}\binom{n-2}{r-2}}
       {\binom{t-2}{r-2}}=O_{q,s,t}(n^{r-2}).
\]
Take $B_0=\{x\in B:x_i\in\{0,a_i\}\text{ for all }i\in I\}$.
Then
\[
  |B\setminus B_0|
  \le\sum_{i\in I}|\{x\in B:x_i\notin\{0,a_i\}\}|
  =O_{q,s,t}(n^{r-1}).
\]
For every $x\in B_0$, we have $\Psi(x)=\mathbf 1_{\supp(x)}$ 
as required.
\end{proof}
We now use \cref{lem:symbol-unify} to reduce $q$-ary
$D_{s,t}$-distance codes to binary constant-weight codes.

\begin{theorem}\label{thm:q-johnson}
For some constants $K_{q,s,t}>0$ and $n_0=n_0(q,s,t)$,
every $D_{s,t}$-distance code $C\subseteq H(n,q)$
with $n\ge n_0$ contains a subcode $C_0$ satisfying
\begin{equation}\label{eq:4.1}
  |C\setminus C_0|\le K_{q,s,t}n^{r-1}.
\end{equation}
Moreover, there exist a set $P\in\binom{[n]}{2t}$,
a coordinatewise Hamming isometry $\Phi$, and
a family $\mathcal F\subseteq\binom{[n]\setminus P}{t}$
such that
\[
  \Phi(C_0)=\{\mathbf{1}_R^{[n]}:R\in\mathcal F\},
\]
where $|R\cap R'|\le t-s$ for distinct
$R,R'\in\mathcal F$.
\end{theorem}
\begin{proof}
Assume $n\ge 3t$ and put $N=n-2t$. If $C$ is a
$(D_{s,t}\setminus\{2t\})$-distance code, then
\cref{lem:delsarte} gives
  \[
    |C| \le \sum_{j=0}^{r-1} \binom{n}{j} (q-1)^j = O_{q,s,t}(n^{r-1}).
  \]
In this case, take $C_0=\mathcal F=\varnothing$,
$\Phi=\mathrm{id}$, and any $P\in\binom{[n]}{2t}$.

Otherwise, choose $x^*,y^*\in C$ with
$d_H(x^*,y^*)=2t$ and put
$P=\{i\in[n]:x_i^*\ne y_i^*\}$.
Choose a coordinatewise Hamming isometry $\Pi$ satisfying
\[
  \Pi(x^*)=\mathbf{0},\quad
  \Pi(y^*)=\mathbf{1}_P^{[n]},
\]
and put $C'=\Pi(C)$.
For $x\in C'$, write $x=(p,u)$ with
$p=x|_P\in\Sigma_q^{|P|}$ and
$u=x|_{[n]\setminus P}\in\Sigma_q^N$.
We first reduce to the layer $\wt(u)=t$, then fix the
restriction to $P$, and finally apply \cref{lem:symbol-unify}.

\addvspace{\medskipamount}
\noindent\textbf{Step 1. Reduction to the layer $\wt(u)=t$.}
\par\addvspace{\smallskipamount}
\noindent For $x=(p,u)\in C'$, put
\begin{equation}\label{eq:teach}
a(x)=|\{i\in P:p_i=1\}|,\quad
  b(x)=|\{i\in P:p_i\notin\{0,1\}\}|,\quad
  c(x)=\wt(u).  
\end{equation}
Since $\mathbf{0},\mathbf{1}_P^{[n]}\in C'$, we have
\[
  d_H(x,\mathbf{0})=a(x)+b(x)+c(x)\le2t,
  \quad
  d_H(x,\mathbf{1}_P^{[n]})=2t-a(x)+c(x)\le2t.
\]
Consequently,
\begin{equation}\label{eq:4.2}
  a(x)+b(x)+c(x)\le2t,\quad
  c(x)\le a(x),\quad
  2c(x)+b(x)\le2t,\quad
  c(x)\le t.
\end{equation}
For $p\in\Sigma_q^{|P|}$ and $0\le k<t$, put
\[
  B_{p,k}=\{u:(p,u)\in C',\ \wt(u)=k\}.
\]
For distinct $u,v\in B_{p,k}$, we have $2s\le d_H((p,u),(p,v))=d_H(u,v)\le2k.$
Thus $|B_{p,k}|\le1$ if $k<s$.
If $k\ge s$, \cref{lem:q-fixed-weight} gives
\[
  |B_{p,k}|
  \le\frac{(q-1)^{k-s+1}\binom{N}{k-s+1}}
           {\binom{k}{k-s+1}}
  =O_{q,s,t}(N^{k-s+1}).
\]
Since $k-s+1\le r-1$, we have
$|B_{p,k}|=O_{q,s,t}(N^{r-1})$.
Hence
\begin{equation}\label{eq:4.3}
  |\{x\in C':c(x)<t\}|
  =\sum_{p\in\Sigma_q^{|P|}}\sum_{k=0}^{t-1}|B_{p,k}|
  =O_{q,s,t}(n^{r-1}).
\end{equation}
By inequalities~\eqref{eq:4.2}, for $x=(p,u)\in C'$,
\[
  c(x)=t
  \quad\Longrightarrow\quad
  a(x)=t,\quad b(x)=0
  \quad\Longrightarrow\quad
  p\in\left\{\mathbf{1}_S^P:S\in\binom{P}{t}\right\}.
\]

 \Needspace{5\baselineskip}
\addvspace{\medskipamount}
\noindent\textbf{Step 2. Reduction to a fixed $S\in\binom{P}{t}$.}
\par\addvspace{\smallskipamount}
\noindent For each $S\in\binom{P}{t}$, put
\[
  C'_S=\{(\mathbf{1}_S^P,u)\in C':\wt(u)=t\}.
\]
For distinct $S,S'\in\binom{P}{t}$ and
$x\in C'_S$, $y\in C'_{S'}$, we have 
$(\supp(x)\cap\supp(y))\setminus P\ne\varnothing,$
since otherwise $d_H(x,y)=|S\triangle S'|+2t>2t$.

If $C'_S=\varnothing$ for every $S\in\binom{P}{t}$,
the conclusion follows from \cref{eq:4.3}
by taking $C_0=\mathcal F=\varnothing$ and $\Phi=\mathrm{id}$.
Otherwise, choose $S_0\in\binom{P}{t}$ with
$C'_{S_0}\ne\varnothing$ and fix $x_0\in C'_{S_0}$.
Put $R_0=\supp(x_0)\setminus P$, so $|R_0|=t$.
For $S\ne S_0$ and $y\in C'_S$, we have
$\supp(y)\cap R_0\ne\varnothing$.

Fix $S\ne S_0$, $j\in R_0$, and
$\alpha\in\Sigma_q\setminus\{0\}$.
Put $Q=[n]\setminus(P\cup\{j\})$ and
\[
  B'=\{y|_Q:y\in C'_S,\ y_j=\alpha\}.
\]
Then $B'$ has constant weight $t-1$ and
$d_H(u,v)\ge2s$ for distinct $u,v\in B'$. By
\cref{lem:q-fixed-weight},
\[
  |\{y\in C'_S:y_j=\alpha\}|=|B'|
  \le\frac{(q-1)^{r-1}\binom{N-1}{r-1}}
           {\binom{t-1}{r-1}}.
\]
Consequently,
\[
  \sum_{S\ne S_0}|C'_S|\le\sum_{S\ne S_0}\sum_{j\in R_0}
  \sum_{\alpha\in\Sigma_q\setminus\{0\}}
  |\{y\in C'_S:y_j=\alpha\}|\le\binom{2t}{t}t(q-1)^r
  \frac{\binom{N-1}{r-1}}{\binom{t-1}{r-1}}=O_{q,s,t}(n^{r-1}).
\]

 \Needspace{5\baselineskip}
\addvspace{\medskipamount}
\noindent\textbf{Step 3. Reduction to binary constant-weight codes.}
\par\addvspace{\smallskipamount}
\noindent Put $B=\{u:(\mathbf{1}_{S_0}^P,u)\in C'_{S_0}\}$.
Then $B$ is a $D_{s,t}$-distance code of constant weight $t$.
By \cref{lem:symbol-unify}, there exist a subcode
$B_0\subseteq B$ and a coordinatewise Hamming isometry
$\Psi$ of $\Sigma_q^N$ fixing $\mathbf{0}$ such that
\begin{equation}\label{eq:4.4}
  |B\setminus B_0|=O_{q,s,t}(N^{r-1}),
  \quad
  \Psi(B_0)\subseteq
  \left\{\mathbf{1}_R^{[n]\setminus P}:
  R\in\binom{[n]\setminus P}{t}\right\}.
\end{equation}
Extend $\Psi$ by the identity on $P$, and let $\Theta$ swap
$0$ and $1$ at the coordinates in $S_0$ and fix all other
coordinates. Put
\[
  C_0=\Pi^{-1}
  \left(\{(\mathbf{1}_{S_0}^P,u):u\in B_0\}\right),
  \quad
  \Phi=\Theta\circ\Psi\circ\Pi.
\]
Then
\[
  \Phi(C_0)=\{\mathbf{1}_R^{[n]}:R\in\mathcal F\}
\]
for some $\mathcal F\subseteq\binom{[n]\setminus P}{t}$.
For distinct $R,R'\in\mathcal F$, it is clear that $2(t-|R\cap R'|)
  =d_H(\mathbf{1}_R^{[n]},\mathbf{1}_{R'}^{[n]})
  \ge2s,$
so $|R\cap R'|\le t-s$. Moreover,
\[
  |C\setminus C_0|
  =|\{x\in C':c(x)<t\}|
    +\sum_{S\ne S_0}|C'_S|
    +|B\setminus B_0|
  =O_{q,s,t}(n^{r-1}).
\]
Choosing $K_{q,s,t}$ sufficiently large gives
inequality~\eqref{eq:4.1}.
\end{proof}

\subsection{Asymptotic bounds for \texorpdfstring{$A_q(n, D_{s,t})$}{Aq(n, D{s,t})}}
Combining \cref{thm:q-johnson,lem:packing}
with the binary lower bound gives the main result of \cref{sec:q-ary}.
\begin{theorem}\label{thm:q-asymptotic}
For fixed integers $q \ge 2$ and $1 \le s \le t$,  as $n \to \infty$, we have
  \begin{equation*}
    A_q(n, D_{s,t}) = \frac{(s-1)!}{t!} n^r + O_{q,s,t}(n^{r-1}).
  \end{equation*}
\end{theorem}

\begin{proof}
Let $C$ be a $q$-ary $D_{s,t}$-distance code with $|C|=A_q(n,D_{s,t})$. 
For sufficiently large $n$,
choose $C_0,P,\mathcal F$ as in \cref{thm:q-johnson}.
Applying \cref{lem:packing}  to $\mathcal F$ and
$[n]\setminus P$, we obtain
\[
  A_q(n,D_{s,t})
  \le |\mathcal F|+K_{q,s,t}n^{r-1}
  \le \frac{\binom{n-2t}{r}}{\binom{t}{r}}+K_{q,s,t}n^{r-1}
  =\frac{(s-1)!}{t!}n^r+O_{q,s,t}(n^{r-1}).
\]
For the asymptotic lower bound, note that $A_q(n, D_{s,t}) \ge A_2(n, D_{s,t})$.
By \cref{thm:parity} for $s = 1$ and \cref{thm:asymptotic}
for $s \ge 2$, we have
  \[
    A_2(n, D_{s,t}) = \frac{(s-1)!}{t!} n^r + O_{s,t}(n^{r-1}),
  \]
which completes the proof.
\end{proof}

\section{Exact bounds and extremal structure of \texorpdfstring{$q$}{q}-ary \texorpdfstring{$D_t$}{Dt}-distance codes}\label{sec:exact}
We first establish a sharp upper bound and characterize
the equality case for $D_t$-distance codes with a common
center. 
We then propose a sufficient condition for the
existence of a common center and use it to derive the exact bounds for $q$-ary $D_t$-distance codes for sufficiently large $n$.
\subsection{Exact bounds and extremal structure of
codes with a common center} \label{subsec:5.1}

We first give a bound on the number of codewords with a nonzero symbol at a fixed coordinate.
\begin{lemma}\label{lem:coordinate-bound}
Let $w\ge1$ and $n\ge(w-1)^2(q-1)+2$.
Suppose $B\subseteq H(n,q)$ has constant weight $w$
and even pairwise Hamming distances. For any $i\in[n]$, put
$A_i=\{x_i:x\in B\}\setminus\{0\}$. Then
\begin{equation}\label{eq:degree}
  d_i(B)=|\{x\in B:x_i\ne 0\}|\le \binom{n-1}{w-1}.
\end{equation}
The inequality is strict if $|A_i|\ge2$.
\end{lemma}

\begin{proof}
The statement applies equally to codes on any coordinate
set of size $n$. We proceed by induction on $w$.
For $w=1$ and $i\in[n]$, distinct $x,y\in B$ with
$i\in\supp(x)\cap\supp(y)$ would satisfy $d_H(x,y)=1$,
a contradiction. Hence $|A_i|\le d_i(B)\le1$.

Suppose $w\ge2$ and fix $i\in[n]$.
If $A_i=\varnothing$, then $d_i(B)=0$.
Put $Q=[n]\setminus\{i\}$.
Since $n-1\ge(w-2)^2(q-1)+2$,
the induction hypothesis applies to codes of
constant weight $w-1$ on $Q$.
If $|A_i|=1$, put
\[
  B'=\{x|_Q:x\in B,\ x_i\ne0\}.
\]
Then $|B'|=d_i(B)$, and $B'$ has constant weight $w-1$
and even pairwise Hamming distances.
Double counting the nonzero symbols of the codewords in $B'$ and the induction hypothesis,
\[
  (w-1)|B'|
  = \sum_{j\in Q}d_j(B')
  \le (n-1)\binom{n-2}{w-2}
  = (w-1)\binom{n-1}{w-1}.
\]
Thus $d_i(B)=|B'|\le\binom{n-1}{w-1}$.

Next we consider the case when $|A_i|\ge2$. For $a\in A_i$, put
$B_{i,a}=\{x\in B:x_i=a\}$ and choose $y^{(a)}\in B$
with $y^{(a)}_i\in A_i\setminus\{a\}$.
Put $R_a=\supp(y^{(a)})\setminus\{i\}$.
For every $x\in B_{i,a}$, we have
$\supp(x)\cap R_a\ne\varnothing$, since otherwise
$d_H(x,y^{(a)})=2w-1$, a contradiction.
Put $B'_{i,a}=\{x|_Q:x\in B_{i,a}\}$.
Then $B'_{i,a}$ has constant weight $w-1$ and even
pairwise Hamming distances. Since $|R_a|=w-1$,
the induction hypothesis gives
\[
  |B_{i,a}|=|B'_{i,a}|
  \le \sum_{j\in R_a}d_j(B'_{i,a})
  \le (w-1)\binom{n-2}{w-2}.
\]
Consequently,
\[
  d_i(B)
  =\sum_{a\in A_i}|B_{i,a}|
  \le(q-1)(w-1)\binom{n-2}{w-2}
  =\frac{(q-1)(w-1)^2}{n-1}\binom{n-1}{w-1}
  <\binom{n-1}{w-1},
\]
where the last inequality follows from
$n-1>(w-1)^2(q-1)$.
\end{proof}
Summing inequality~\eqref{eq:degree} over all $i\in [n]$
gives the following bound.
\begin{theorem}\label{thm:fixed}
Let $w\ge1$ and $n\ge(w-1)^2(q-1)+2$.
Suppose $B\subseteq H(n,q)$ has constant weight $w$ and even pairwise Hamming distances. Then
\[
  |B|\le \binom{n}{w}.
\]
Moreover, equality holds if and only if
\[
  \Psi(B)=
  \left\{\mathbf{1}_S:S\in\binom{[n]}{w}\right\}
\]
for some coordinatewise Hamming isometry $\Psi$
fixing $\mathbf{0}$.
\end{theorem}

\begin{proof}
Double counting the nonzero symbols of all codewords in $B$ and combining \cref{lem:coordinate-bound},
\[
  w|B|=\sum_{i=1}^n d_i(B)
  \le n\binom{n-1}{w-1}
  =w\binom{n}{w}.
\]
Hence $|B|\le\binom{n}{w}$.
Moreover, if $|B|=\binom{n}{w}$, then equality holds in
inequality~\eqref{eq:degree} for every $i\in[n]$.
By \cref{lem:coordinate-bound},
\[
  |\{x_i:x\in B\}\setminus\{0\}|\le1
  \quad (i\in[n]).
\]
Since $|B|=\binom{n}{w}$, there exists a coordinatewise
Hamming isometry $\Psi$ fixing $\mathbf{0}$ such that
\[
  \Psi(B)=
  \left\{\mathbf{1}_S:S\in\binom{[n]}{w}\right\}.
\]
Conversely, every code of this form attains the bound.
\end{proof}

\begin{definition}
Let  $W_t=\{\ell\in\mathbb Z_{\ge0}:
  \ell\le t,\ \ell\equiv t\pmod 2\}$.
A word $c\in H(n,q)$ is a \emph{common center}
of a $D_t$-distance code $C$ if
$d_H(x,c)\in W_t$ for every $x\in C$.
\end{definition}

\begin{corollary}\label{cor:centered}
Let $n\ge\max\{2t+3,(t-1)^2(q-1)+2\}$.
If a $D_t$-distance code $C\subseteq H(n,q)$ has a common center,
then $|C|\le A_2(n,D_t)$, with equality if and only if $C$ is
Hamming-isometric to $\mathcal{E}_t(n)$.
\end{corollary}

\begin{proof}
Applying a Hamming isometry, we may assume that
$\mathbf{0}$ is a common center of $C$. For $\ell\in W_t$,
put $C_\ell=\{x\in C:\wt(x)=\ell\}$.
By \cref{thm:fixed}, we have
$|C_\ell|\le\binom{n}{\ell}$ for $\ell\ge1$,
and the same bound holds trivially for $\ell=0$.
Hence, by \cref{thm:parity},
\[
  |C|=\sum_{\ell\in W_t}|C_\ell|
  \le\sum_{\ell\in W_t}\binom{n}{\ell}
  =|\mathcal E_t(n)|=A_2(n,D_t).
\]
If equality holds, then $|C_\ell|=\binom{n}{\ell}$
for every $\ell\in W_t$.
By \cref{thm:fixed}, applying an isometry fixing
$\mathbf{0}$, we may assume that
\[
  C_t=\left\{\mathbf{1}_S:S\in\binom{[n]}{t}\right\}.
\]
For $\ell\in W_t$ with $0<\ell<t$, fix $y\in C_\ell$
and $i\in\supp(y)$.
Since $n-\ell\ge t-1$, there exists $S\in\binom{[n]}{t}$
such that $S\cap\supp(y)=\{i\}$. Then
\[
   d_H(\mathbf{1}_S,y)
  =t+\ell-1-\delta_{y_i,1}
  \equiv0\pmod 2.
\]
Since $t\equiv\ell\pmod 2$, we have $y_i=1$.
Thus $y\in \{0,1\}^n$ with $\wt(y)=\ell$ for any $y\in C_\ell$, i.e., $C_\ell=\left\{\mathbf{1}_S:S\in\binom{[n]}{\ell}\right\}$. 
Therefore, we obtain 
$C=\mathcal E_t(n)$.
Conversely, every code Hamming-isometric to $\mathcal E_t(n)$
attains the bound.
\end{proof}
\subsection{Existence of a common center and proof of the main theorem}
In \cref{subsec:5.1}, we established the sharp upper bound for codes with a
common center.
 Now we show that every $D_t$-distance code
of size at least $A_2(n,D_t)$ has a common center for
$t\ge2$ and sufficiently large $n$.

\begin{definition}
For $n\ge2t$, a $D_t$-distance code $C\subseteq H(n,q)$
is called normalized if $C$ contains both $\mathbf{0}$ and $\mathbf{1}_P^{[n]}$ for $P=[2t]$.
\end{definition}
In what follows, we set $P=[2t]$ and $N=n-2t$.
For a normalized code $C$, rewrite each $x\in C$ as
$x=(p,u)$ with $p=x|_P\in\Sigma_q^{|P|}$ and
$u=x|_{[n]\setminus P}\in\Sigma_q^N$.
With $a(x),b(x),c(x)$ defined in \cref{eq:teach}, we have $\wt(u)\le t$
by inequality~\eqref{eq:4.2}.
For $0\le j\le t$, define the $j$-th layer by 
\[
  C^{(j)}=\{x=(p,u)\in C:\wt(u)=j\}.
\]

We first estimate the size of the layer $C^{(t)}$.
\begin{lemma}\label{lem:outer-t}
Let $C$ be a normalized $D_t$-distance code.
If $N\ge(t-1)^2(q-1)+2$ and $C$ has no common center, then
\[
  |C^{(t)}|\le t\binom{2t}{t}\binom{N-1}{t-1}.
\]
\end{lemma}

\begin{proof}
For any $x\in C^{(t)}$, it is clear that $c(x)=\wt(u)=t$.
It follows from inequality~\eqref{eq:4.2} that $b(x)=0$.
Namely, the nonzero symbols in $x|_P$ must equal $1$.
For $S\in\binom{P}{t}$, put
$C_S=\{(\mathbf{1}_S^P,u)\in C^{(t)}\}$, then we obtain  $|C^{(t)}|=\sum_{S\in\binom{P}{t}}|C_S|.$
It suffices to show that
$|C_S|\le t\binom{N-1}{t-1}$ for every $S\in\binom{P}{t}$.

Fix $S\in\binom{P}{t}$ and put $c=(\mathbf{1}_S^P,\mathbf{0})$.
Since $C$ has no common center, there exists
$(p,v)\in C$ such that $d_H((p,v),c)\notin W_t$.
For $(\mathbf{1}_S^P,u)\in C_S$, we have
$\supp(u)\cap\supp(v)\ne\varnothing$, since otherwise
\[
   d_H((p,v),(\mathbf{1}_S^P,u))=d_H(p,\mathbf{1}_S^P)+\wt(v)+t
  =d_H((p,v),c)+t\in D_t,
\]
which implies $d_H((p,v),c)\in W_t$, a contradiction.
Put $B_S=\{u:(\mathbf{1}_S^P,u)\in C_S\}$.
Then $B_S$ has constant weight $t$ and even
pairwise Hamming distances.
By \cref{lem:coordinate-bound},
\[
  |C_S|=|B_S|\le\sum_{i\in\supp(v)}d_i(B_S)\le|\supp(v)|\binom{N-1}{t-1}\le t\binom{N-1}{t-1}.
\]
This completes the proof.
\end{proof}
Next we bound the remaining  layers $C^{(j)}$ with $1\leq j <t$.
\begin{lemma}\label{lem:lower}
Let $C$ be a normalized $D_t$-distance code.
If $1\le j<t$ and $N\ge(j-1)^2(q-1)+2$, then
\begin{equation}\label{eq:lower}
  |C^{(j)}|
  \le 4^tq^{t-j}\binom{N}{j}
  +16^tq^{2(t-j)}j^2\binom{N-1}{j-1}.
\end{equation}
\end{lemma}

\begin{proof}
Put $k=t-j$ and, for fixed $p\in\Sigma_q^{|P|}$, define
\[
  B_p=\{u:(p,u)\in C^{(j)}\}.
\]
Since $B_p$ has constant weight $j$ and even pairwise
Hamming distances, \cref{thm:fixed} gives
$|B_p|\le\binom{N}{j}$.
Define
\[
  \mathcal{P}
  =\left\{p\in\Sigma_q^{|P|}:
  |B_p|>j^2\binom{N-1}{j-1}\right\}.
\]
For distinct $p,p'\in\mathcal{P}$, fix $v\in B_{p'}$.
By \cref{lem:coordinate-bound},
\[
  |\{u\in B_p:\supp(u)\cap\supp(v)\ne\varnothing\}|
\le\sum_{i\in\supp(v)}d_i(B_p)
  \le j\binom{N-1}{j-1}
  \le j^2\binom{N-1}{j-1}<|B_p|.
\]
Hence there exists $u\in B_p$ with
$\supp(u)\cap\supp(v)=\varnothing$. Thus
$d_H(p,p')+2j=d_H((p,u),(p',v))\in D_t,$ 
which implies $d_H(p,p')\in D_k$.
By \cref{lem:delsarte},
\[
  |\mathcal{P}|
  \le \sum_{a=0}^k\binom{2t}{a}(q-1)^a
  \le 4^tq^k.
\]
For every $p$ with $B_p\ne\varnothing$, it follows from inequalities~\eqref{eq:4.2} that  $|\{i\in P:p_i\notin\{0,1\}\}|\le 2t-2j= 2k$.
Hence
\[
  |\{p\in\Sigma_q^{|P|}:B_p\ne\varnothing\}|
  \le \sum_{a=0}^{2k}\binom{2t}{a}2^{2t-a}(q-2)^a
  \le 16^tq^{2k}.
\]
Consequently,
\[
  |C^{(j)}|=\sum_{p\in\mathcal{P}}|B_p|
    +\sum_{p\in\Sigma_q^{|P|}\setminus\mathcal{P}}|B_p|\le 4^tq^k\binom{N}{j}
    +16^tq^{2k}j^2\binom{N-1}{j-1}.
\]
This completes the proof.
\end{proof}
The preceding bounds on the weight layers give the
following sufficient condition for the existence of
a common center.
\begin{lemma}\label{lem:numerical}
For $t\ge2$, let $C$ be a normalized $D_t$-distance code.
If $N\ge t^2 4^{t+1}q^2$ and $|C|\ge\binom{N}{t}$,
then $C$ has a common center.
\end{lemma}

\begin{proof}
By contradiction, we suppose that $C$ has no common center.
By \cref{lem:delsarte},
\begin{equation}\label{eq:zero-bound}
  |C^{(0)}|
  =|\{p\in\Sigma_q^{|P|}:(p,\mathbf{0})\in C\}|
  \le\sum_{a=0}^{t}\binom{2t}{a}(q-1)^a
  \le4^tq^t.
\end{equation}
For $1\le k\le t$, we have
\begin{equation}\label{eq:ratio}
  \frac{\binom{N}{t-k}}{\binom{N}{t}}
  =\prod_{m=t-k+1}^{t}\frac{m}{N-m+1}
  \le\left(\frac{t}{N-t+1}\right)^k
  \le\left(\frac{2t}{N}\right)^k.
\end{equation}
Put $\theta=\frac{2tq^2}{N}
  \le\frac{1}{2t\cdot4^t}
  \le\frac{1}{64}.$
Since $N\ge(t-1)^2(q-1)+2$,  using
$\binom{N-1}{j-1}=\frac{j}{N}\binom{N}{j}$,  we obtain from \cref{lem:outer-t,lem:lower}
and together with inequalities~\eqref{eq:zero-bound} and~\eqref{eq:ratio}, give
\[
  \begin{aligned}
  \frac{|C|}{\binom{N}{t}}
  &=\frac{1}{\binom{N}{t}}\sum_{j=0}^{t}|C^{(j)}|\\
  &\le\frac{t^2 4^t}{N}
    +4^t\sum_{k=1}^{t}\left(\frac{2tq}{N}\right)^k
    +\frac{16^t t^3}{N}
      \sum_{k=1}^{t-1}\left(\frac{2tq^2}{N}\right)^k\\
  &\le\frac{1}{4q^2}
    +\left(\frac{4^t}{q}+\frac{16^t t^3}{N}\right)
      \frac{\theta}{1-\theta}\\
  &\le\frac{1}{4q^2}
    +\frac{1/(2tq)+1/(8q^2)}{1-\theta}\\
  &\le\frac{1}{16}+\frac{10}{63}<1.
  \end{aligned}
\]

This contradicts with $|C|\ge\binom{N}{t}$.
\end{proof}
Combining \cref{cor:centered,lem:numerical}, we obtain
the main result of this section.
\begin{theorem}\label{thm:main}
Let $t\ge2$ and $n\ge2t+t^2 4^{t+1}q^2$. Then
\[
  A_q(n,D_t)=A_2(n,D_t)=\sum_{j=0}^{t}\binom{n-1}{j}.
\]
Moreover, every extremal code is Hamming-isometric to $\mathcal{E}_t(n)$.
\end{theorem}

\begin{proof}
Since $A_q(n,D_t)\ge A_2(n,D_t)$, it suffices to prove that 
a $D_t$-distance code $C\subseteq H(n,q)$ with
$|C|\ge A_2(n,D_t)$ must yield $|C|= A_2(n,D_t)$. 
Put $2\tau=\max_{x,y\in C}d_H(x,y).$
Then $1\le\tau\le t$. If $\tau=1$,
\cref{lem:delsarte} and $n>2q-1$ give
\[
  |C|\le1+n(q-1)
  <1+\binom{n}{2}
  =A_2(n,D_2)
  \le A_2(n,D_t),
\]
a contradiction.
Thus $2\le\tau\le t$. Applying a Hamming isometry,
we may assume that $C$ is a normalized $D_\tau$-distance code.
Since $n-2\tau\ge\tau^2 4^{\tau+1}q^2$ and 
\[
  |C|\ge A_2(n,D_t)\ge A_2(n,D_\tau)
  \ge\binom{n-2\tau}{\tau},
\]
applying \cref{lem:numerical} to $\tau$ in place of $t$,
implies that $C$ has a common center with respect to $W_\tau$.
Since $n\ge\max\{2\tau+3,(\tau-1)^2(q-1)+2\}$,
\cref{cor:centered} gives
\[
  A_2(n,D_t)\le |C|\le A_2(n,D_\tau).
\]
By \cref{thm:parity},
\[
  0\ge A_2(n,D_t)-A_2(n,D_\tau)
  =\sum_{j=\tau+1}^{t}\binom{n-1}{j}\ge0.
\]
Since $\binom{n-1}{j}>0$ for $0\le j\le t$,
we obtain $\tau=t$ and $|C|=A_2(n,D_t)$. Therefore,
\[
  A_q(n,D_t)=A_2(n,D_t)=\sum_{j=0}^{t}\binom{n-1}{j}.
\]
The equality characterization in \cref{cor:centered}
implies that $C$ is Hamming-isometric to $\mathcal{E}_t(n)$.
\end{proof}
\section{Conclusion}
For fixed $q,s,t$, we obtain the asymptotic formula for
$A_q(n,D_{s,t})$ by reducing $D_{s,t}$-distance codes to binary constant-weight codes after deleting $O_{q,s,t}(n^{t-s})$ codewords. For $t\ge2$ and sufficiently large $n$, every $D_t$-distance code of size at least $A_2(n,D_t)$ has a common center. The weight layers about this center give the exact value of $A_q(n,D_t)$ and characterize
the extremal codes up to Hamming isometry.
\section*{Acknowledgments}

The authors thank Wei-Hsuan Yu for his presentation on exact bounds for
$\{2,4\}$-distance codes, which motivated this work.
This research is supported by National Natural Science Foundation of China No.\ 12571353 and Natural Science Foundation of Shanghai No.\ 24ZR1455100.

\printbibliography[title={References}]

\end{document}